\documentclass[11pt]{amsart}
\usepackage[T1]{fontenc}
\usepackage{lmodern}
\usepackage{amsmath,amssymb,microtype}
\usepackage[hidelinks]{hyperref}
\newtheorem{theorem}{Theorem}[section]
\newtheorem{lemma}[theorem]{Lemma}
\newtheorem{corollary}[theorem]{Corollary}
\numberwithin{equation}{section}
\newcommand{\Z}{\mathbb Z}
\newcommand{\Q}{\mathbb Q}
\newcommand{\R}{\mathbb R}
\title{SUMS OF SEVERAL LINEAR TRANSFORMATIONS}
\author{Xiao-Hui Yan}
\address{School of Mathematics and Statistics, Anhui Normal University,
Wuhu 241002, P. R. China}
\email{yanxiaohui\_1992@163.com}
\subjclass[2020]{Primary 11B13; Secondary 11B30, 52A40}
\keywords{Sumset, linear transformation, Brunn--Minkowski inequality}
\date{}
\hypersetup{pdftitle={SUMS OF SEVERAL LINEAR TRANSFORMATIONS},
pdfauthor={Xiao-Hui Yan}}
\begin{document}

\begin{abstract}
Let $\mathcal L_1,\ldots,\mathcal L_k$ be irreducible and coprime
linear transformations from $\Z^d$ to $\Z^d$. We prove that, for every
finite nonempty set $A\subseteq\Z^d$,
\[
 |\mathcal L_1A+\cdots+\mathcal L_kA|
 \ge \left(\sum_{i=1}^k|\det\mathcal L_i|^{1/d}\right)^d|A|
      -O\bigl(|A|^{1-1/d}\bigr),
\]
where the implied constant depends only on the transformations.
This confirms the conjecture of Conlon and Lim on the error term
for sums of several linear transformations. The exponent $1-1/d$ is
best possible in general.
\end{abstract}
\maketitle

\section{Introduction}

For finite subsets $A,B$ of an abelian group, write
$A+B=\{a+b:a\in A,\ b\in B\}$. For an integer $\lambda$, let
$\lambda\cdot A=\{\lambda a:a\in A\}$. Bukh \cite[Theorem~2]{Bukh}
proved that, for fixed integers $\lambda_1,\ldots,\lambda_k$ with
$\gcd(\lambda_1,\ldots,\lambda_k)=1$ and finite nonempty sets
$A\subseteq\Z$,
\[
 |\lambda_1\cdot A+\cdots+\lambda_k\cdot A|
 \ge (|\lambda_1|+\cdots+|\lambda_k|)|A|-o(|A|)
 \qquad (|A|\to\infty).
\]
For two distinct positive coprime integers, Balog and Shakan
\cite[Theorem~1.1]{BS} replaced $o(|A|)$ by a constant depending only
on the two integers. Shakan \cite[Theorem~1.1]{Shakan} obtained a
constant error term for any fixed tuple of coprime integers.

Let $d,k\ge1$ be integers and let $\mathcal L_1,\ldots,\mathcal L_k$
be integer $d\times d$ matrices. We write $I_d$ for the identity
matrix.
For $A\subseteq\R^d$, put $\mathcal L_iA=\{\mathcal L_i a:a\in A\}$
and
\[
 S(A)=\mathcal L_1A+\cdots+\mathcal L_kA,\qquad
 c=\left(\sum_{i=1}^k|\det\mathcal L_i|^{1/d}\right)^d.
\]
If $E\subseteq\R^d$ is compact and has positive volume, then the
Brunn--Minkowski inequality \cite{GardnerBM} gives
\[
 \operatorname{vol}(S(E))^{1/d}
 \ge \sum_{i=1}^k\operatorname{vol}(\mathcal L_i E)^{1/d}
 =c^{1/d}\operatorname{vol}(E)^{1/d}.
\]
For finite sets $A\subseteq\Z^d$, Conlon and Lim \cite[Section~1]{CL}
gave examples in which a rational subspace or a sublattice prevents
the lower bound $|S(A)|\ge c|A|-o(|A|)$. In their reformulation of a
conjecture of Bukh, they imposed the following two conditions.

Following \cite[Definitions~1.2 and~1.3]{CL}, we call the family
$\mathcal L_1,\ldots,\mathcal L_k$ \emph{irreducible} if there are no
subspaces $U,V\subseteq\Q^d$ with $0<\dim U=\dim V<d$ such that
$\mathcal L_iU\subseteq V$ for every $i$. The family is \emph{coprime}
if $|\det P\det Q|\ge1$ whenever $P,Q\in\operatorname{GL}_d(\Q)$
and $P\mathcal L_iQ$ has integer entries for every $i$.
Under these assumptions, Conlon and Lim \cite[Conjecture~1.4]{CL}
conjectured that $|S(A)|\ge c|A|-o(|A|)$. They further conjectured
that the error term can be taken to be $O(|A|^{1-1/d})$
\cite[Conjecture~6.2]{CL}.

For $k=2$, Conlon and Lim \cite[Theorem~1.5]{CL} proved that
$|S(A)|\ge c|A|-O(|A|^{1-\sigma})$, where $\sigma>0$ and the
implied constant depend only on the pair.
The author \cite[Theorem~1.3]{Yan}
obtained the conjectured exponent $1-1/d$ in this case.

For $k$ nonsingular transformations, Lopez Bruch, Jing and Mudgal
\cite[Theorem~1.2]{LBJM} proved that irreducibility implies
\[
 |S(A)|\ge k^d|A|-O_{d,k}(|A|^{1-\delta}),
\]
where $\delta=\delta(d,k)>0$. If $|\det\mathcal L_i|=1$ for each $i$,
then $k^d=c$. They also obtained the coefficient $c$ when $k$ is even
and the transformations can be grouped into irreducible, coprime pairs.
In this case their error is $O(|A|^{1-\delta'})$, where both
$\delta'>0$ and the implied constant may depend on the entire family.
Conlon and Lim \cite[Theorem~1.7]{Algebraic} determined the optimal
coefficient, with error $o(|A|)$, for irreducible, coprime families
such that the matrices $P\mathcal L_i$ commute pairwise for some
$P\in\operatorname{GL}_d(\Q)$. When this coefficient is greater
than $c$, their estimate gives $|S(A)|\ge c|A|$ for all sufficiently
large $|A|$.

In this paper, we prove Conjecture~6.2 of Conlon and Lim for
arbitrary $k$.

\begin{theorem}\label{thm:main}
Let $d$ and $k$ be positive integers, and let $\mathcal L_1,\ldots,\mathcal L_k$ be an irreducible, coprime
family of integer $d\times d$ matrices. There is a constant $D>0$,
depending only on the family, such that every finite nonempty set
$A\subseteq\Z^d$ satisfies
\[
 \left|\sum_{i=1}^k \mathcal L_iA\right|
 \ge\left(\sum_{i=1}^k|\det \mathcal L_i|^{1/d}\right)^d|A|
            -D|A|^{1-1/d}.
\]
\end{theorem}

The exponent $1-1/d$ is best possible in general. Conlon and Lim
\cite[Section~6]{CL} gave an example in dimension two, and Lopez Bruch,
Jing and Mudgal \cite[Proposition~1.3]{LBJM} gave examples for every
$d\ge2$. The following family of three matrices gives this order of
error in every dimension. Let $\mathcal L_1=I_d$, let $\mathcal L_2$
cyclically permute the coordinate vectors, and let $\mathcal L_3$
change the sign of the first coordinate. If $P,Q\in\operatorname{GL}_d(\Q)$
and all $P\mathcal L_iQ$ are integral, then $PQ$ is integral, so $|\det P\det Q|\ge1$.
Thus the family is coprime.

To see that the family is irreducible, suppose $\dim U=\dim V$ and
$\mathcal L_iU\subseteq V$ for all three matrices. Since
$\mathcal L_1=I_d$, we have $U=V$. As $\mathcal L_2^d=I_d$, the space $U$
is invariant under the change of sign in each coordinate, obtained by
conjugating $\mathcal L_3$ by a power of $\mathcal L_2$. If $J_j$
changes the sign in coordinate $j$, then for each $x\in U$,
\[
 x_j e_j=\tfrac12(x-J_jx)\in U,
\]
where $e_j$ is the $j$th coordinate vector. Thus a nonzero $U$
contains some $e_j$, and invariance under $\mathcal L_2$ gives
$U=\Q^d$.

For each positive integer $m$, put $A=\{0,\ldots,m-1\}^d$. The sum $S(A)$ is a translate of
$\{0,\ldots,3m-3\}^d$. Since $c=3^d$, we have
\[
 c|A|-|S(A)|=3^dm^d-(3m-2)^d
 \asymp_d m^{d-1}=|A|^{1-1/d}.
\]

When the family contains a nonsingular matrix and at least one other
nonzero matrix, Lemma~\ref{lem:model} allows us to replace any finite
nonempty $A\subseteq\Z^d$ satisfying $|S(A)|\le c|A|$ by a set
$A'\subseteq[-R,R]^d\cap\Z^d$ with $|A'|=|A|$, $|S(A')|=|S(A)|$,
and $R^d\ll |A|$.

Suppose now that $k\ge2$ and all the matrices are nonsingular.
Consider a sequence of such sets $A'$ with $|A'|\to\infty$ and
$|S(A')|/|A'|\to c$. By Lemmas~\ref{lem:profile}
and~\ref{lem:finite-critical-partition}, after passage to a subsequence
each sufficiently large $A'$ is the disjoint union of its intersections
$A'_1,\ldots,A'_r$ with fixed lattice cosets. Each part has size
$(1/r+o(1))|A'|$, and the sets $S(A'_1),\ldots,S(A'_r)$ lie in
distinct cosets of a second lattice. We can therefore add the lower
bounds for the individual parts, since
\[
 |S(A')|\ge\sum_{j=1}^r |S(A'_j)|.
\]

\section{Finite quotients and a sumset estimate}\label{sec:finite-mixed}

We first give the finite group inequality used below. It is a special
case of Christ's H\"older--Brascamp--Lieb inequality
\cite[Theorem~1.1]{Christ}. Let $B,B_1,\ldots,B_m$ be finite abelian
groups with $m\ge1$, let $\phi_j:B\to B_j$ be homomorphisms, and let
$0\le s_j\le1$. Suppose that
\begin{equation}\label{eq:subgroup-HBL}
 |H|\le\prod_{j=1}^m|\phi_j H|^{s_j}\qquad(H\le B).
\end{equation}
Then for nonnegative functions $v_j$ on $B_j$ we have
\begin{equation}\label{eq:finite-HBL}
 \sum_{x\in B}\prod_{j=1}^m v_j(\phi_j x)^{s_j}
 \le \prod_{j=1}^m\left(\sum_{y\in B_j}v_j(y)\right)^{s_j}.
\end{equation}
Throughout this section we omit factors with exponent zero.

\begin{proof}[Proof of \eqref{eq:finite-HBL}]
If all $s_j=0$, then \eqref{eq:subgroup-HBL} with $H=B$ gives
$|B|=1$, and \eqref{eq:finite-HBL} follows. We may now discard the
zero exponents and assume
$s_j>0$ for all $j$. If some $v_j$ is identically zero, both sides
of \eqref{eq:finite-HBL} vanish. Otherwise, by homogeneity, we may
assume that $\sum_{y\in B_j}v_j(y)=1$ for each $j$.

Write $F(v)$ for the left side of \eqref{eq:finite-HBL}, where
$v=(v_1,\ldots,v_m)$. By compactness, $F$ attains a maximum $M$
among the normalized tuples. Taking $v_j=\mathbf1_{\{0\}}$ for
each $j$ gives $M\ge1$. Among the tuples satisfying $F(v)=M$,
choose one for which $\sum_j\sum_{y\in B_j}v_j(y)^2$ is least.
Put
\[
 w_j(t)=\sum_{y\in B_j}v_j(y)v_j(t-y)\qquad(t\in B_j).
\]
On expanding $F(v)^2$ and collecting the pairs $(x,x')$ with
$x+x'=z$, we obtain
\[
 F(v)^2=\sum_{z\in B}\sum_{x\in B}
 \prod_j\big(v_j(\phi_j x)v_j(\phi_j z-\phi_j x)\big)^{s_j}.
\]
For fixed $z$, the function $y\mapsto v_j(y)v_j(\phi_j z-y)$
has sum $w_j(\phi_j z)$. By the definition of $M$ and homogeneity,
the inner sum is at most $M\prod_j w_j(\phi_j z)^{s_j}$. Also
$\sum_t w_j(t)=(\sum_y v_j(y))^2=1$. Thus, with
$w=(w_1,\ldots,w_m)$, we have
\[
 M^2=F(v)^2\le M F(w)\le M^2.
\]
In particular, $F(w)=M$.

For a function $u$ on $B_j$, write $\|u\|_2^2=\sum_{t\in B_j}u(t)^2$
and $(\tau_y u)(t)=u(t-y)$. Since $w_j=\sum_y v_j(y)\tau_y v_j$,
expanding the squares gives
\[
 \sum_{y\in B_j}v_j(y)\|\tau_yv_j-w_j\|_2^2
   =\|v_j\|_2^2-\|w_j\|_2^2.
\]
Hence $\|w_j\|_2\le\|v_j\|_2$ for each $j$. By our choice of $v$
and the fact that $F(w)=M$, equality holds for every $j$. Thus
$\tau_yv_j=w_j$ whenever $v_j(y)>0$. Let $H_j$ be the subgroup
generated by the differences of points in the support of $v_j$.
The last equality shows that $v_j$ is invariant under translation
by $H_j$. Fix a point $a_j$ in its support. Every other support
point lies in $a_j+H_j$ by the definition of $H_j$, and invariance
gives $v_j(y)=v_j(a_j)>0$ throughout this coset. Thus
$v_j=|H_j|^{-1}\mathbf1_{a_j+H_j}$.

Since $F(v)=M\ge1$, there is an $x_0\in B$ with
$\phi_jx_0\in a_j+H_j$ for every $j$. Put
$H=\bigcap_j\phi_j^{-1}(H_j)$. The summand defining $F(v)$ is
positive precisely on $x_0+H$. By \eqref{eq:subgroup-HBL} and
$\phi_jH\subseteq H_j$, we get
\[
 M=|H|\prod_j |H_j|^{-s_j}
   \le\prod_j\left(\frac{|\phi_j H|}{|H_j|}\right)^{s_j}\le1.
\]
This proves \eqref{eq:finite-HBL}.
\end{proof}

\begin{lemma}\label{lem:finite}
Let $k\ge1$, and let $T_1,\ldots,T_k:G\to G'$ be homomorphisms of finite abelian groups.
Suppose that $|\sum_iT_iH|\ge|H|$ for every subgroup $H\le G$.
For $x=(x_1,\ldots,x_k)\in G^k$ put
$S_j x=\sum_{i=1}^k T_i x_{i+j}$ $(1\le j\le k)$, where indices
on the coordinates are read modulo $k$. For nonnegative functions
$f_i$ on $G$ and $g_j$ on $G'$ we have
\begin{multline}\label{eq:cyclic-functional}
 \sum_{x\in G^k}\prod_{i=1}^k f_i(x_i)^{1-1/k}
                 \prod_{j=1}^k g_j(S_jx)^{1/k}\\
 \le \prod_{i=1}^k\left(\sum_{u\in G} f_i(u)\right)^{1-1/k}
      \prod_{j=1}^k\left(\sum_{v\in G'}g_j(v)\right)^{1/k}.
\end{multline}
In particular, for nonempty sets $A_1,\ldots,A_k\subseteq G$,
\begin{equation}\label{eq:cyclic-sets}
 \prod_{i=1}^k |A_i|\le
      \prod_{j=1}^k\left|\sum_{i=1}^k T_i A_{i+j}\right|.
\end{equation}
Consequently $|\sum_iT_iX|\ge |X|$ for every $X\subseteq G$.
\end{lemma}

\begin{proof}
For a product $P=H_1\times\cdots\times H_k$ of subgroups of $G$ put
$R(P)=|P|/\prod_j|S_jP|$. For two such products $P,Q$, we have
$S_j(P+Q)=S_jP+S_jQ$ and $S_j(P\cap Q)\subseteq S_jP\cap S_jQ$.
Hence the identity $|U+V||U\cap V|=|U||V|$ for finite subgroups gives
\[
 R(P+Q)R(P\cap Q)\ge R(P)R(Q).
\]
Choose $P$ with $R(P)$ maximal, and with $|P|$ as large as possible
subject to this condition. Let $Q=H_2\times\cdots\times H_k\times H_1$,
with $Q=P$ if $k=1$. Since $S_jQ=S_{j+1}P$ with indices read modulo $k$,
$R(Q)=R(P)$. The last inequality gives $R(P+Q)=R(P)$, so
$P+Q=P$ by the choice of $|P|$. As $Q\subseteq P$ and $|Q|=|P|$,
we have $Q=P$. Thus $P=H^k$ for a subgroup $H\le G$, and
\[
 R(P)=\left(\frac{|H|}{|\sum_iT_iH|}\right)^k\le1.
\]
It follows that $|P|\le\prod_j|S_jP|$ for every product of subgroups.

Now let $U\le G^k$, and let $\pi_i$ be projection onto the $i$th
coordinate. Put $P=\prod_i\pi_iU$. Since $U\le P$, the induced map
$P/U\to S_jP/S_jU$ is onto for each $j$. It follows that
\[
 |P|\le\prod_j|S_jP|\le
       (|P|/|U|)^k\prod_j|S_jU|.
\]
Since $|P|=\prod_i|\pi_iU|$, this yields
\[
 |U|\le\prod_i|\pi_iU|^{1-1/k}\prod_j|S_jU|^{1/k}.
\]
Thus \eqref{eq:subgroup-HBL} holds for the maps $\pi_i,S_j$ with
the indicated exponents. Applying \eqref{eq:finite-HBL} gives
\eqref{eq:cyclic-functional}.

To obtain \eqref{eq:cyclic-sets}, put $A=A_1\times\cdots\times A_k$
and take $f_i=\mathbf1_{A_i}$ and $g_j=\mathbf1_{S_j A}$
in \eqref{eq:cyclic-functional}. Each $x\in A$ contributes one to
the sum on the left. Hence
\[
 |A|\le |A|^{1-1/k}\prod_j |S_jA|^{1/k},
\]
which gives \eqref{eq:cyclic-sets} since $|A|>0$. Taking all the
$A_i$ equal to $X$ proves the last assertion for nonempty $X$.
It also holds for $X=\varnothing$.
\end{proof}

\begin{lemma}\label{lem:finite-quotients}
Let $\mathcal L_1,\ldots,\mathcal L_k$ be coprime integer $d\times d$
matrices. For every positive integer $q$ and every
$X\subseteq(\Z/q\Z)^d$, we have
\[
 |\mathcal L_1 X+\cdots+\mathcal L_kX|\ge |X|.
\]
\end{lemma}

\begin{proof}
Let $\pi:\Z^d\to(\Z/q\Z)^d$ be reduction modulo $q$. For a
subgroup $H\le(\Z/q\Z)^d$, choose integer matrices $B,D$ whose
columns are bases of $\pi^{-1}(H)$ and
$\pi^{-1}(\sum_i\mathcal L_iH)$, respectively. For each $i$ we have
$\mathcal L_i\pi^{-1}(H)\subseteq\pi^{-1}(\sum_j\mathcal L_jH)$,
so $D^{-1}\mathcal L_i B$ has integer entries. By coprimality,
\[
 1\le\frac{|\det B|}{|\det D|}
   =\frac{[\Z^d:\pi^{-1}(H)]}{[\Z^d:\pi^{-1}(\sum_i\mathcal L_iH)]}
   =\frac{|\sum_i\mathcal L_iH|}{|H|}.
\]
The assertion now follows from Lemma~\ref{lem:finite}.
\end{proof}

\begin{lemma}\label{lem:box}
Let $R\ge1$ and let $X_1,\ldots,X_k$ be nonempty subsets of
$[-R,R]^d\cap\Z^d$. Then
\begin{equation}\label{eq:cl62-box-BM}
 |X_1+\cdots+X_k|\ge
 \left(\sum_{i=1}^k|X_i|^{1/d}\right)^d-O_{d,k}(R^{d-1}).
\end{equation}
\end{lemma}

\begin{proof}
Put $X=X_1+\cdots+X_k$. For $I\subseteq\{1,\ldots,d\}$ let
$\pi_I$ denote projection onto the coordinates indexed by $I$,
with $|\pi_\varnothing X|=1$. By Lopez Bruch, Jing and Mudgal
\cite[Lemma~3.3]{LBJM},
\[
 |X|\ge \left(\sum_{i=1}^k|X_i|^{1/d}\right)^d
       -\sum_{I\subsetneq\{1,\ldots,d\}}(k-1)^{d-|I|}|\pi_I X|.
\]
For every proper $I$, the inclusion $X\subseteq[-kR,kR]^d$
gives $|\pi_I X|\le(2kR+1)^{|I|}\ll_{d,k}R^{d-1}$. Summing
over $I$ gives \eqref{eq:cl62-box-BM}.
\end{proof}

\section{A box model for small image sums}\label{sec:model}

Throughout this section
$\mathcal L_1,\ldots,\mathcal L_k$ are irreducible, $\mathcal L_1$ is
nonsingular, and at least one of $\mathcal L_2,\ldots,\mathcal L_k$ is
nonzero. All implied constants in this section may depend on these
matrices in addition to the parameters indicated.
We shall show that if $A\subseteq\Z^d$ is finite and nonempty and
$|S(A)|\le K|A|$ for some $K\ge1$, there is a set
$A'\subseteq[-R,R]^d\cap\Z^d$ with $R^d\ll_K |A|$ such that
$|A'|=|A|$ and $|S(A')|=|S(A)|$. Put
$V=\Q^d$ and $T_i=\mathcal L_1^{-1}\mathcal L_i$ for $1\le i\le k$,
and let $\mathcal A$ be the rational algebra generated by
$I_d,T_2,\ldots,T_k$. For a finite set $X$ and a positive integer $h$, write $hX$ for the
sum of $h$ copies of $X$.

There is no nonzero proper $\mathcal A$-invariant subspace of $V$.
Indeed, for such a subspace $U$ we would have
$\mathcal L_iU\subseteq\mathcal L_1U$ for all $i$, with
$\dim\mathcal L_1U=\dim U$, contrary to irreducibility.

By identifying a matrix with its columns, we regard $\mathcal A$ as
a submodule of $V^d$ under left multiplication. Every submodule of
$V^h$ is a direct sum of copies of $V$. To see this, use induction
on $h$. The case $h=1$ follows from irreducibility. For $h>1$,
let $p$ be the projection of a submodule $M\subseteq V^h$ onto the
first $h-1$ coordinates. If $\ker p=0$, then $M$ is isomorphic to
$p(M)$ and the assertion follows by induction. Otherwise
$\ker p=\{0\}^{h-1}\times V$. For each $(x,y)\in M$ we have
$(0,y)\in\ker p$, so $(x,0)=(x,y)-(0,y)\in M$. Hence
\[
 M=(p(M)\times\{0\})\oplus(\{0\}^{h-1}\times V).
\]
Applying the induction hypothesis to $p(M)$ proves the assertion. In particular,
there are
$\mathcal A$-linear maps $\theta_1,\ldots,\theta_t:V\to\mathcal A$ such
that $\mathcal A=\bigoplus_{l=1}^t\theta_l(V)$.

\begin{lemma}\label{lem:algebra-images}
Let $C_1,\ldots,C_u\in\mathcal A$ and $K\ge1$ be fixed. If $A$ is a
finite nonempty subset of $\Z^d$ such that
\[
 |\mathcal L_1A+\cdots+\mathcal L_kA|\le K|A|,
\]
then
\[
 \left|\sum_{j=1}^u(C_jA-C_jA)\right|
 \ll_{K,C_1,\ldots,C_u}|A|.
\]
\end{lemma}

\begin{proof}
We may translate $A$ so that $0\in A$, since each $C_jA-C_jA$ is
invariant under translation of $A$.
Let $Y=T_2A+\cdots+T_kA$. Since $\mathcal L_1$ is invertible,
$|A+Y|\le K|A|$. By Ruzsa's covering lemma and the
Pl\"unnecke--Ruzsa inequality
\cite[Lemma~2.14 and Corollary~6.29]{TV}, there is a set $X$ such that
\begin{equation}\label{eq:word-Y}
 |X|\le K,\qquad Y\subseteq X+(A-A),\qquad
 |hY-hY|\le K^{2h}|A|\quad(h\ge1).
\end{equation}
For $2\le i\le k$ we have $T_iA\subseteq Y$ and hence
\[
 T_iY\subseteq T_iX+(T_iA-T_iA)\subseteq T_iX+(Y-Y).
\]
We claim that for every nonempty product $W$ of $T_2,\ldots,T_k$ there
are an integer $h\ge1$ and a finite set $F$ such that
\begin{equation}\label{eq:word-F}
 WA\subseteq F+h(Y-Y),
\end{equation}
where $h$ and $|F|$ are bounded in terms of $W$ and $K$. For $W=T_i$
this follows from $0\in Y$. If \eqref{eq:word-F} holds for $W$, then
\[
 T_iWA\subseteq T_iF+h(T_iX-T_iX)+2h(Y-Y).
\]
Thus \eqref{eq:word-F} holds for $T_iW$ with $2h$ in place of $h$
and at most $|F||X|^{2h}$ translates. The claim follows by induction.

We next show that these products span $\mathcal A$ over $\Q$. The
space $U=\sum_{i=2}^k T_iV$ is nonzero and $T_iU\subseteq T_iV
\subseteq U$ for $2\le i\le k$. Thus $U=V$. By
$\mathcal A$-linearity of the $\theta_l$,
\[
 \mathcal A=\sum_l\theta_l(V)
   =\sum_l\sum_{i=2}^k\theta_l(T_iV)
   =\sum_{i=2}^kT_i\mathcal A.
\]
Every element of $\mathcal A$ is a linear combination of $I_d$ and
products of $T_2,\ldots,T_k$. Thus the right side is spanned by
nonempty products, as claimed.

Write each $C_j$ as a rational linear combination of such products,
and choose a positive integer $q$ clearing all the denominators. If
$qC_j=\sum_W b_W W$, then
\[
 (qC_j)A\subseteq
 \sum_{W:\,b_W>0} b_W(WA)-\sum_{W:\,b_W<0}|b_W|(WA),
\]
where the coefficients on the right give numbers of summands and an
empty sum is $\{0\}$. By \eqref{eq:word-F},
$\sum_j((qC_j)A-(qC_j)A)$ is covered by a bounded number of translates
of $h(Y-Y)$ for a fixed $h$. Now \eqref{eq:word-Y} bounds the cardinality of this set by
$O_{K,C_1,\ldots,C_u}(|A|)$. Multiplication by $q$ is injective on $V$,
which proves the lemma.
\end{proof}

Let $\mathcal O=\mathcal A\cap\operatorname{Mat}_d(\Z)$. Clearing
denominators in a rational basis of $\mathcal A$ shows that this ring
is a full additive lattice in $\mathcal A$. Choose an integral basis
$e_1=I_d,e_2,\ldots,e_s$, which is possible since $I_d$ is primitive in
$\mathcal O$.

\begin{lemma}\label{lem:structure}
Fix $K\ge1$. Let $A\subseteq\Z^d$ be finite with $0\in A$ and
$|\sum_i\mathcal L_i A|\le K|A|$. There are a positive integer $r\ll_K1$, vectors
$g_1,\ldots,g_r\in V$, and positive integers $N_1,\ldots,N_r$ with
the following property. Let $F:\mathcal A^r\to V$ and
$B\subseteq (\mathcal A\otimes_\Q\R)^r$ be given by
\[
 F(z)=\sum_{j=1}^r z_jg_j,\qquad
 B=\left\{(z_j)_j:z_j=\sum_{a=1}^s c_{aj}e_a,\quad
        c_{aj}\in\R,\ |c_{aj}|\le N_j\right\}.
\]
Then $P=F(B\cap\mathcal O^r)$ satisfies $A\subseteq P$ and
$|P|\ll_K |A|$.
\end{lemma}

\begin{proof}
If $A=\{0\}$, take $r=1$, $g_1=0$ and $N_1=1$. Suppose that
$|A|\ge2$. Since $0\in A$, Lemma~\ref{lem:algebra-images} with
$C_1=C_2=I_d$ gives $|A+A|\ll_K |A|$. By Freiman's theorem for
torsion-free groups \cite[Theorem~5.33]{TV}, $A$ is contained in a
proper progression
\[
 g_0+\left\{\sum_{j=1}^r n_jg_j:n_j\in\Z,\ 0\le n_j\le N_j\right\}
\]
of rank $r\ll_K1$ and cardinality $O_K(|A|)$. By properness,
$\prod_j(N_j+1)\ll_K |A|$. We may omit all $j$ with $N_j=0$.

Since $0\in A$, the difference set of the progression contains $A$.
Writing it as $Q=\{\sum_j n_jg_j:n_j\in\Z,\ |n_j|\le N_j\}$, we obtain
\[
 |Q+A|\le |Q+Q|\le\prod_j(4N_j+1)\ll_K |A|.
\]
Ruzsa's covering lemma now gives $Q\subseteq X+(A-A)$ for some
$X$ with $|X|\ll_K1$. Expanding the coefficients in the basis
$e_1,\ldots,e_s$ gives $F(B\cap\mathcal O^r)=\sum_{a=1}^s e_a Q$.
As $e_1=I_d$ and $0\in Q$, it follows that
\[
 A\subseteq P=\sum_{a=1}^s e_aQ
 \subseteq \sum_{a=1}^s e_aX+\sum_{a=1}^s(e_aA-e_aA).
\]
The first sum on the right has at most $|X|^s$ elements and the
second has cardinality $O_K(|A|)$ by Lemma~\ref{lem:algebra-images}.
Hence $|P|\ll_K|A|$.
\end{proof}

For a rational vector space $E$, write $E_\R=E\otimes_\Q\R$. If
$B$ is a symmetric convex body centered at the origin, put
$\|z\|_B=\inf\{v\ge0:z\in vB\}$. For the box in
Lemma~\ref{lem:structure}, put $n=sr$. For $a\in\mathcal A$, let
$H(a)$ be the operator norm of left multiplication by $a$ in the basis
$e_1,\ldots,e_s$, with the maximum norm on the coordinates. All the
coefficients in the $j$th copy of $\mathcal A$ range over
$[-N_j,N_j]$. It follows that $aB\subseteq H(a)B$ for each $a$.

\begin{lemma}\label{lem:short-kernel}
Let $F,B,P$ be as in Lemma~\ref{lem:structure} and let $U\ge1$.
There is a quotient $\pi:\mathcal A^r\to E$ of rational
$\mathcal A$-modules and an $\mathcal A$-linear map $F':E\to V$ with
$F=F'\pi$ and the following properties. The group
$\Lambda=\pi(\mathcal O^r)$ is a full lattice in $E_\R$. For
$B'=\pi_{\R}(B)$, the map $F'$ is injective on $\Lambda\cap UB'$ and
$|\Lambda\cap UB'|\ll_{K,U}|P|$.
\end{lemma}

\begin{proof}
Put $H_0=\max(1,\max_{1\le a\le s}H(e_a))$ and $D=2U+nH_0+2$. For $u\ge1$, let $K_u$ be the rational
$\mathcal A$-span of all $x\in\ker F\cap\mathcal O^r$ with
$\|x\|_B\le u$. These subspaces are nested and are contained in
$\ker F$, since $F$ is $\mathcal A$-linear.
Among $1,D,\ldots,D^{n+1}$ there are consecutive scales
$u,Du$ with $K_u=K_{Du}$, since the dimension can increase at most
$n$ times. Set $E=\mathcal A^r/K_u$. The quotient is rational, so
the image $\Lambda$ of the full integral lattice is a full lattice
in $E_\R$. Since $\pi$ commutes with the action of $\mathcal A$,
we have $\mathcal O\Lambda\subseteq\Lambda$ and
$aB'\subseteq H(a) B'$ for every $a\in\mathcal A$.

Choose a rational basis $w_1,\ldots,w_h$ of $K_u$ from the vectors
$e_a x$ with $x\in\ker F\cap\mathcal O^r$ and $\|x\|_B\le u$.
Then $w_l\in\mathcal O^r$ and $\|w_l\|_B\le H_0u$ for all $l$.
Let $v\ge0$ and $y\in\Lambda\cap vB'$. Take $w\in\mathcal O^r$ and
$z\in vB$ such that $\pi w=\pi_\R z=y$. Write
$w-z=\sum_l c_lw_l$ and choose integers $m_l$ with
$|c_l-m_l|\le1/2$. The vector $w'=w-\sum_l m_lw_l$ satisfies
$w'\in\mathcal O^r$, $\pi w'=y$, and
\[
 \|w'\|_B
 \le \|z\|_B+\sum_l |c_l-m_l|\,\|w_l\|_B
 \le v+nH_0u.
\]

If $y\in\Lambda\cap 2UB'$ and $F'y=0$, then $Fw'=F'y=0$ and
$\|w'\|_B\le 2U+nH_0u<Du$. Thus $w'\in K_{Du}=K_u$ and $y=0$.
The difference of two points of $\Lambda\cap UB'$ lies in
$\Lambda\cap 2UB'$, proving the required injectivity. The same lift
with $v=U$ gives
\[
 F'(\Lambda\cap UB')\subseteq F\big((U+nH_0u)B\cap\mathcal O^r\big).
\]
Since $u\le D^n$ and every $N_j\ge1$, the integral points of
$(U+nH_0u)B$ are covered by $O_{K,U}(1)$ translates of
$B\cap\mathcal O^r$, by subdividing each coordinate interval.
Each translate has image of cardinality $|P|$. The assertion follows.
\end{proof}

\begin{lemma}\label{lem:model}
Let $\mathcal L_1,\ldots,\mathcal L_k$ be irreducible, with
$\mathcal L_1$ nonsingular and at least one other matrix nonzero.
Fix $K\ge1$. If $A\subseteq\Z^d$ is finite and nonempty with
$|\sum_i\mathcal L_iA|\le K|A|$, there are $R\ge1$ and
$A'\subseteq[-R,R]^d\cap\Z^d$ such that
\[
 |A'|=|A|,\qquad |\sum_i \mathcal L_i A'|=|\sum_i \mathcal L_i A|,
 \qquad R^d\ll_K|A|.
\]
All constants may depend on the given irreducible family.
\end{lemma}

\begin{proof}
If $|A|=1$, take $A'=\{0\}$ and $R=1$. Suppose that $|A|\ge2$.
By translation we may assume that $0\in A$. Let $F,B,P$ be as in
Lemma~\ref{lem:structure}. Let $v_1,\ldots,v_d$ be the standard
basis of $V$. Multiplying each $\theta_l$ by a fixed positive integer,
we may suppose that $\theta_l(v_a)\in\mathcal O$ for every $l,a$.
Choose an integer $m\ge1$ such that $mT_i\in\mathcal O$ for all $i$.
Put
\[
 H_* = \max(1,\max_{l,a}H(\theta_l(v_a))),\qquad
 U=1+nH_*+\sum_i H(mT_i),
\]
and take $\pi,E,B',\Lambda,F'$ as in Lemma~\ref{lem:short-kernel}.
Here $0<\dim_\Q E\le n$, since the image of $F'$ contains $A$.
The maps $\theta_l$, the basis of $\mathcal O$, and $m$ can all be
fixed in terms of the matrices alone. Since $n=sr\ll_K1$, the possible
values of $U$ lie in a finite set depending only on $K$ and the matrices.

We first write $E$ as a direct sum of copies of $V$. Put $W_0=0$.
If $W_{j-1}\subsetneq E$ has been constructed, choose
$u_j\in\Lambda\setminus W_{j-1}$ of least $B'$-norm and put
$\lambda_j=\|u_j\|_{B'}$. The images of the standard integral basis
of $\mathcal O^r$ span $E$ and belong to $B'$, so $0<\lambda_j\le1$.
Since $\mathcal A=\sum_l\theta_l(V)$, there is an $l$ for which
$\theta_l(V)u_j\not\subseteq W_{j-1}$. Otherwise $u_j=I_d u_j\in W_{j-1}$.
For this $l$ put $J_j(x)=\theta_l(x)u_j$ for $x\in V$. Its
composition with the projection onto $E/W_{j-1}$ is a nonzero
$\mathcal A$-linear map from $V$, so its kernel is zero by
irreducibility. Hence
$W_j=W_{j-1}\oplus J_j(V)$ has dimension $jd$. This gives
$W_h=E$ for some $h$ with $dh\le n$, and
$0<\lambda_1\le\cdots\le\lambda_h\le1$. The vectors
$w_{ja}=J_j(v_a)$ form a rational basis of $E$. Since
$\theta_l(v_a)\in\mathcal O$ and
$\theta_l(v_a)B'\subseteq H_*B'$, we have
$w_{ja}\in\Lambda\cap H_*\lambda_j B'$.

Let $\Lambda_0$ be the lattice generated by the $w_{ja}$, and fix an
integer $Q=\lfloor2nH_*\rfloor+1\ll_K1$. Each coset of $\Lambda_0$ in $\Lambda$ has a
representative with all its coordinates in this basis in $[0,1)$.
Divide $[0,1)^{dh}$ into $Q^{dh}$ cubes of side $1/Q$. If representatives of
distinct cosets lay in the same cube, their difference would be a
nonzero lattice point. Let $j$ be the largest index of a nonzero block of coordinates.
This point lies outside $W_{j-1}$, but its norm is at most
$nH_*\lambda_j/Q<\lambda_j$. It follows that
$\tau=[\Lambda:\Lambda_0]\le Q^n\ll_K1$.

We next bound the coordinates of a real vector
$y=\sum_{i\le j,a}c_{ia}w_{ia}$ whose last nonzero block is $j$.
Put $\sigma=\max_a|c_{ja}|$. There are integers
$1\le b\le Q^n$ and $p_{ia}$ such that
\[
 |b c_{ia}/\sigma-p_{ia}|\le 1/Q\qquad(i\le j,\ 1\le a\le d).
\]
Indeed, two of the $Q^n+1$ vectors of fractional parts of
$(v c_{ia}/\sigma)_{ia}$, $v=0,1,\ldots,Q^n$, lie in the same
cube of side $1/Q$. Some $c_{ja}/\sigma$ is $1$ or $-1$, so the
corresponding $p_{ja}$ is $b$ or $-b$. Thus
$\sum p_{ia}w_{ia}$ is a lattice point outside $W_{j-1}$, and
\[
 \lambda_j\le\left\|\sum p_{ia}w_{ia}\right\|_{B'}
 \le \frac{b}{\sigma}\|y\|_{B'}+\frac{nH_*}{Q}\lambda_j.
\]
Consequently $\lambda_j\sigma\le 2Q^n\|y\|_{B'}$.
The norm of $y-\sum_a c_{ja}w_{ja}$ is therefore at most
$(1+2dH_*Q^n)\|y\|_{B'}$. Removing the last nonzero block in
turn, at most $h$ times, shows that every coefficient of a vector in
$B'$ satisfies $|c_{ja}|\ll_K1/\lambda_j$, since $Q^n$ and $h$ are
bounded in terms of $K$ and the matrices. For $y\in\Lambda$ the
vector $\tau y$ belongs to $\Lambda_0$, so its coordinates are integers.
Thus for each $y\in\Lambda\cap B'$ there are $z_j(y)\in\Z^d$ such that
\[
 \tau y=\sum_{j=1}^h J_j(z_j(y)),\qquad
 \|z_j(y)\|_\infty\ll_K 1/\lambda_j.
\]

For each $a\in A$, the inclusion $A\subseteq F(B\cap\mathcal O^r)$
gives a point $y_a\in\Lambda\cap B'$ with $F'y_a=a$. Its uniqueness
follows from Lemma~\ref{lem:short-kernel}. Let $a_1,\ldots,a_k\in A$.
Since $mT_i\in\mathcal O$ and $mT_iB'\subseteq H(mT_i)B'$, we have
\[
 \sum_i mT_i y_{a_i}\in\Lambda\cap UB',\qquad
 F'\left(\sum_i mT_i y_{a_i}\right)
   =m\mathcal L_1^{-1}\sum_i\mathcal L_i a_i.
\]
By injectivity on $\Lambda\cap UB'$, two tuples give the same
$\sum_i\mathcal L_i a_i$ if and only if their sums
$\sum_i mT_i y_{a_i}$ agree. Moreover, $\mathcal A$-linearity gives
\[
 \tau\sum_i mT_i y_{a_i}
    =\sum_{j=1}^h J_j\left(\sum_i mT_i z_j(y_{a_i})\right).
\]
Since $E=\bigoplus_{j=1}^h J_j(V)$ and each $J_j$ is injective, this
is equivalent to equality of the vectors $\sum_i mT_i z_j(y_{a_i})$
for every $j$.

Following \cite[Section~5]{Algebraic}, we choose integer weights to
represent these vectors in $\Z^d$. Choose $C_1\ge1$, depending only
on $K$ and the given matrices, so that for each
$j$ both $\|z_j(y_a)\|_\infty$ and
$\|\sum_i mT_i z_j(y_{a_i})\|_\infty$ are at most
$M_j=\lceil C_1/\lambda_j\rceil$. This is possible since the matrices
$mT_i$ are fixed. Set $b_1=1$ and $b_{j+1}=(2M_j+1)b_j$ for
$1\le j\le h$. For $z_j\in\Z^d$ with $\|z_j\|_\infty\le M_j$, the
sum $\sum_j b_jz_j$ determines each $z_j$. In fact, reduction modulo
$2M_1+1$ determines $z_1$, and subtraction of $z_1$ followed by
division by $2M_1+1$ gives the remaining vectors successively.

Put $\phi(a)=\sum_j b_j z_j(y_a)$. The map $a\mapsto\phi(a)$ is
injective, since $\phi(a)$ determines every $z_j(y_a)$ and hence
$y_a$ and $a$. As
\[
 m\mathcal L_1^{-1}\sum_i \mathcal L_i\phi(a_i)
   =\sum_j b_j\left(\sum_i mT_i z_j(y_{a_i})\right),
\]
two tuples give the same sum on the left exactly when they give
the same $\sum_i\mathcal L_i a_i$. Thus
$|\sum_i \mathcal L_i\phi(A)|=|\sum_i \mathcal L_i A|$.

It remains to bound the size of the box containing $\phi(A)$. For
each $a\in A$,
\[
 \|\phi(a)\|_\infty\le\sum_{j=1}^h b_j M_j
   =\tfrac12\sum_{j=1}^h(b_{j+1}-b_j)
   =\tfrac12\left(\prod_{j=1}^h(2M_j+1)-1\right).
\]
The vectors $\sum_{j,a} n_{ja}w_{ja}$ with
$|n_{ja}|\le\lfloor1/\lambda_j\rfloor$, $n_{ja}\in\Z$, are distinct
by linear independence and have $B'$-norm at most $dhH_*\le U$.
Therefore
\[
 \prod_j(2M_j+1)^d
 \ll_K\prod_j(2\lfloor1/\lambda_j\rfloor+1)^d
 \le |\Lambda\cap UB'|\ll_K |P|\ll_K |A|,
\]
where we used $\lambda_j\le1$ and $dh\le n\ll_K1$ in the first
inequality. Taking $A'=\phi(A)$ and
$R=\prod_j(2M_j+1)$ proves the lemma.
\end{proof}

\section{Residue counts in a box}\label{sec:dense}

Throughout this section $\mathcal L_1,\ldots,\mathcal L_k$ are fixed
coprime integer matrices. Let $I=\{1\le i\le k:\det\mathcal L_i\ne0\}$
and put
\[
 d_i=|\det\mathcal L_i|,\qquad a_i=d_i^{1/d}\quad(i\in I),
 \qquad c=\left(\sum_{i\in I}a_i\right)^d.
\]
When $I$ is empty we take $c=0$. Fix an integer $b\ge2$ divisible
by $d_i$ for every $i\in I$. For $m\ge1$, let $G_m=(\Z/b^m\Z)^d$,
and let $\pi_m:G\to G_m$ be the projection from the inverse limit
$G=\varprojlim_m G_m$. We identify $\Z^d$ with its image in $G$ under
reduction modulo all $b^m$. The same notation $\mathcal L_i$ and $S$
will be used for the induced maps and their sumsets on $G_m$ and $G$.
Write $\nu$ for normalized Haar measure on $G$ and $\nu^k$ for its
product measure on $G^k$. Each residue class modulo $b^m$ has measure
$b^{-md}$. We identify a function on $G_m$ with its pullback to $G$
and use the $L^2(\nu)$ norm throughout this section.

Suppose that $u_m$ is a uniformly bounded sequence of functions on
$G_m$, and that the average of $u_{m+1}$ on each class modulo $b^m$
equals $u_m$ there. For $r\ge m$, the same holds for $u_r$, so
\[
 \|u_r-u_m\|_2^2=\|u_r\|_2^2-\|u_m\|_2^2.
\]
Since $\|u_m\|_2^2$ is increasing and bounded, $u_m$ converges
in $L^2(\nu)$ to a function $u$ whose averages modulo $b^m$ are $u_m$.
Conversely, for each bounded measurable $u$ on $G$, its class
averages converge to $u$ in $L^2(\nu)$, since functions constant on
residue classes are dense in $L^2(\nu)$. For finitely many such
sequences we may choose a common subsequence on which convergence also
holds almost everywhere, by taking the squared $L^2$ errors to be summable.

For $x=(x_1,\ldots,x_k)\in G^k$, let
$S_jx=\sum_i\mathcal L_i x_{i+j}$, where the subscripts are read modulo
$k$. By Lemma~\ref{lem:finite-quotients}, $\sum_i\mathcal L_iG_m=G_m$.
Each fibre of $S_j:G_m^k\to G_m$ therefore has $|G_m|^{k-1}$ elements.
It follows that $\nu^k(S_j^{-1}B)=\nu(B)$ for each residue class $B$,
and hence for all Borel sets $B\subseteq G$.

For $k\ge2$ and nonnegative bounded measurable functions $u_i,v_j$ on $G$,
we have
\begin{multline}\label{eq:compact-product}
 \int_{G^k}\prod_i u_i(x_i)^{1-1/k}\prod_j v_j(S_jx)^{1/k}\,d\nu^k(x)\\
 \le \prod_i\left(\int_G u_i\,d\nu\right)^{1-1/k}
      \prod_j\left(\int_G v_j\,d\nu\right)^{1/k}.
\end{multline}
Indeed, if the functions are constant on classes modulo $b^m$,
divide both sides of \eqref{eq:cyclic-functional} by $|G_m|^k$.
For general $u_i,v_j$, pass to a common subsequence on which their
class averages converge almost everywhere. Since
$\nu^k(S_j^{-1}B)=\nu(B)$, this convergence also holds after
composition with $S_j$. Now \eqref{eq:compact-product} follows by dominated
convergence.

\begin{lemma}\label{lem:dense}
Let $\delta>0$, $R\ge1$, and $A\subseteq[-R,R]^d\cap\Z^d$ with
$|A|\ge\delta R^d$. Then
\[
 |S(A)|\ge c|A|-o(R^d)\qquad(R\to\infty).
\]
Here the error is uniform in $A$ for fixed $\delta$ and fixed matrices.
If the family contains both a nonsingular matrix and a nonzero singular
matrix, there exists $\varepsilon>0$, depending only on the family and $\delta$, such that every
sequence of such sets with $R\to\infty$ satisfies
$\liminf |S(A)|/|A|\ge c(1+\varepsilon)$.
\end{lemma}

\begin{proof}
If $I$ is empty, then $c=0$ and the first assertion is immediate. Suppose
that $I$ is nonempty. If $k=1$, coprimality implies
$|\det\mathcal L_1|=1$, so $|S(A)|=|A|$. Assume $k\ge2$.
Let $R_n\to\infty$ and $A_n\subseteq[-R_n,R_n]^d\cap\Z^d$ with
$N_n=|A_n|\ge\delta R_n^d$. Write $Y_n=S(A_n)$. Both $A_n$ and
$Y_n$ lie in a box $[-C R_n,C R_n]^d$ for a fixed $C$, so $|Y_n|\ll N_n$.
Pass to a subsequence on which $|Y_n|/N_n$ tends to its lower limit $T$.

Fix $m$ and put $q=b^m$. Each residue class modulo $q$ contains at
most $(2C R_n/q+1)^d$ points of this box. By a diagonal choice of a
further subsequence, the limits
\begin{align*}
 f_m(u)&=\lim_{n\to\infty}\frac{q^d}{N_n}|\{x\in A_n:x\equiv u\pmod q\}|,\\
 g_m(u)&=\lim_{n\to\infty}\frac{q^d}{N_n}|\{y\in Y_n:y\equiv u\pmod q\}|
\end{align*}
exist for all $m$ and $u\in G_m$. Since $q$ is fixed while $n\to\infty$,
the box count and $N_n\ge\delta R_n^d$ give a common upper bound for
$f_m$ and $g_m$ independent of $m$. A class modulo $b^m$ splits into
$b^d$ classes modulo $b^{m+1}$, so both sequences satisfy the
class-average identity above. Denote their $L^2$ limits by $f$ and $g$.
They are nonnegative and bounded, and
\[
 \int_G f\,d\nu=1,\qquad \int_G g\,d\nu=T.
\]

For $i\in I$, let $s_1,\ldots,s_d$ be the positive invariant factors
of $\mathcal L_i$. Since $s_1\cdots s_d=d_i$ and $d_i\mid q$,
Smith normal form gives
\[
 |\ker(\mathcal L_i:G_m\to G_m)|
 =\prod_{j=1}^d\gcd(s_j,q)=d_i.
\]
Every nonempty fibre therefore has $d_i$ points.
Define
\[
 F_{i,m}(x)=\frac1{d_i}
 \sum_{\substack{u\in G_m\\ \mathcal L_i u=\mathcal L_i\pi_m x}} f_m(u).
\]
The function $F_{i,m}$ is the average of $f$ on the set of points $x'$
satisfying $\mathcal L_i x'\equiv\mathcal L_i x\pmod{b^m}$. For these
points the adjugate identity gives $d_i(x'-x)\equiv0\pmod{b^m}$.
Since $d_i\mid b$, this implies $x'\equiv x\pmod{b^{m-1}}$.
Thus the partition defining $F_{i,m}$ refines the partition modulo
$b^{m-1}$. For $m\ge2$, orthogonal projection in $L^2(\nu)$ gives
\[
 \|F_{i,m}-f\|_2\le\|f_{m-1}-f\|_2\longrightarrow0.
\]

Fix $u_1,\ldots,u_k\in G_m$ with $f_m(u_i)>0$ for each $i$, and
choose $x_i\in G$ with $\pi_m x_i=u_i$. All the prescribed classes
meet $A_n$ for sufficiently large $n$. For $i\in I$, let
\[
 V_{i,n}=\{\mathcal L_i x:x\in A_n,\ \mathcal L_i x\equiv \mathcal L_i u_i\pmod q\}.
\]
By the injectivity of $\mathcal L_i$ on $\Z^d$,
\[
 \lim_{n\to\infty}\frac{q^d|V_{i,n}|}{N_n}
 =\sum_{\substack{u\in G_m\\\mathcal L_i u=\mathcal L_i u_i}} f_m(u)
 =d_i F_{i,m}(x_i).
\]
Each $V_{i,n}$ lies in a single residue class modulo $q$. Subtract a
representative of that class in $[0,q-1]^d$ and divide by $q$. The
resulting sets lie in a box of radius $O(1+R_n/q)$. Writing $V_n=\sum_{i\in I}V_{i,n}$ and applying
Lemma~\ref{lem:box}, we obtain
\begin{equation}\label{eq:residue-box-sum}
 |V_n|\ge\left(\sum_{i\in I}|V_{i,n}|^{1/d}\right)^d
                 -O\big((1+R_n/q)^{d-1}\big).
\end{equation}
For each $i\notin I$, choose a point of $A_n$ in class $u_i$ and
add its image to $V_n$. The translated set lies in the class
$\sum_i\mathcal L_i u_i$ of $Y_n$. For fixed $q$, we have
\[
 \frac{q^d}{N_n}(1+R_n/q)^{d-1}\ll_{q,\delta} R_n^{-1}.
\]
Multiplying \eqref{eq:residue-box-sum} by $q^d/N_n$ and letting
$n\to\infty$, we obtain
\begin{equation}\label{eq:residue-class-bm}
 g_m(S_kx)\ge\left(\sum_{i\in I}a_i F_{i,m}(x_i)^{1/d}\right)^d .
\end{equation}

Now suppose that $\mathcal L_s$ is nonzero and singular. We show that the
right side of \eqref{eq:residue-class-bm} can be multiplied by
$1+\varepsilon f_m(u_s)$, where $\varepsilon>0$ depends only on $\delta$
and the matrices. Choose a nonzero row $\ell$ of $\mathcal L_s$.
Let $w_n$ be the difference between the largest and smallest values
of $\ell(x)$ for $x\in A_n$, $x\equiv u_s\pmod q$. Choose a coordinate
with a nonzero coefficient in $\ell$. For any fixed values of the other
$d-1$ coordinates there are $O(1+w_n/q)$ possible values of this
coordinate, since consecutive admissible values differ by at least $q$.
The other coordinates each have $O(1+R_n/q)$ choices. Thus, for all
sufficiently large $n$,
\[
 \frac{f_m(u_s)N_n}{2q^d}
 \le |\{x\in A_n:x\equiv u_s\pmod q\}|
 \ll (1+w_n/q)(1+R_n/q)^{d-1}.
\]
For $R_n\ge q$, multiplying by $q^d$ and using $N_n\ge\delta R_n^d$
gives $q+w_n\ge 2c_0 f_m(u_s)R_n$, where $c_0>0$ depends only on
$\delta$ and the matrices. Since $q$ is fixed and $f_m(u_s)>0$,
we have $w_n\ge c_0 f_m(u_s)R_n$ for all sufficiently large $n$.
The threshold for $n$ may depend on $m$, $u_s$ and the sequence.

Take two points at which $\ell$ attains these extreme values, and let
$h_n$ be the difference of their images under $\mathcal L_s$. Then
$h_n\equiv0\pmod q$ and $\|h_n\|_\infty\ge w_n$. Let $j$ be the
least positive integer with $j\|h_n\|_\infty$ greater than the diameter
of $V_n$ in the maximum norm. Since this diameter is $O(R_n)$ and
$f_m$ is uniformly bounded, we have $j\ll 1/f_m(u_s)$. The sets
$V_n$ and $V_n+jh_n$ are disjoint. Comparing the $j$ successive
translates gives
\[
 |V_n|=|(V_n+jh_n)\setminus V_n|
 \le\sum_{a=1}^j |(V_n+ah_n)\setminus(V_n+(a-1)h_n)|
 =j|(V_n+h_n)\setminus V_n|.
\]
For each $i\notin I$ with $i\ne s$, fix a point of $A_n$ in class
$u_i$. Using the two points in class $u_s$ at which $\ell$ attains
its extreme values, we see that the class $\sum_i\mathcal L_i u_i$
of $Y_n$ contains a translate of $V_n\cup(V_n+h_n)$. Thus this class
contains at least $(1+1/j)|V_n|\ge(1+\varepsilon f_m(u_s))|V_n|$ points.

We now let $m\to\infty$. Choose a subsequence on which $g_m\to g$, $f_m\to f$
and $F_{i,m}\to f$ almost everywhere. The functions $g_m(S_jx)$ converge
to $g(S_jx)$ for almost every $x\in G^k$, since $S_j$ preserves
normalized measure as shown above. Write $h=g/c$ and
$\beta_i=a_i/\sum_{l\in I}a_l$ for $i\in I$. For almost every
$x=(x_1,\ldots,x_k)$ with $f(x_i)>0$ for every $i$, the convergence
$f_m(x_i)\to f(x_i)$ gives $f_m(x_i)>0$ for all $i$ once $m$ is
sufficiently large on this subsequence. Passing to the limit in
\eqref{eq:residue-class-bm} and applying the weighted
arithmetic--geometric mean inequality, we obtain
\begin{equation}\label{eq:residue-amgm}
 h(S_kx)\ge \left(\sum_{i\in I}\beta_i f(x_i)^{1/d}\right)^d
       \ge \prod_{i\in I}f(x_i)^{\beta_i}.
\end{equation}
If $\mathcal L_s$ is nonzero and singular, the preceding estimate
also gives the factor $1+\varepsilon f(x_s)$ in the lower bound for
$h(S_kx)$. In this case put $F=f(1+\varepsilon f)$, and otherwise put
$F=f$. Apply \eqref{eq:residue-amgm} to each cyclic permutation of
$x_1,\ldots,x_k$ and multiply the $k$ inequalities. We obtain
\begin{equation}\label{eq:residue-product}
 \prod_{j=1}^k h(S_jx)\ge\prod_{i=1}^k F(x_i)
       \qquad\text{for almost every }x\in G^k.
\end{equation}
Indeed, each $f(x_i)$ occurs with total exponent
$\sum_{l\in I}\beta_l=1$. In the singular case each factor
$1+\varepsilon f(x_i)$ occurs once. If some $f(x_i)=0$, the right side
of \eqref{eq:residue-product} vanishes. Take $u_i=F$ and $v_j=h$ in
\eqref{eq:compact-product}. By \eqref{eq:residue-product},
\begin{align*}
 \left(\int F\,d\nu\right)^k
 &\le \int_{G^k}\prod_i F(x_i)^{1-1/k}\prod_j h(S_jx)^{1/k}\,d\nu^k(x)\\
 &\le \left(\int F\,d\nu\right)^{k-1}\int h\,d\nu .
\end{align*}
Thus $T/c=\int h\,d\nu\ge\int F\,d\nu$. This gives $T\ge c$
in general. In the singular case it gives
$T/c\ge1+\varepsilon\int f^2\,d\nu\ge 1+\varepsilon$, since
$\nu(G)=\int f\,d\nu=1$. The constant $\varepsilon$ is independent of
the sequence. Since the original sequence was arbitrary and
$\delta R_n^d\le N_n\le(2R_n+1)^d$, the first bound is uniform in $A$.
\end{proof}

\begin{corollary}\label{lem:qualitative}
Let $\mathcal L_1,\ldots,\mathcal L_k$ be irreducible and coprime. Uniformly over all
finite nonempty $A\subseteq\Z^d$, one has
\[
 |S(A)|\ge c|A|-o(|A|)\qquad (|A|\to\infty).
\]
If the family contains both a nonsingular and a nonzero singular
matrix, then, for some $\eta>0$ depending only on the family,
$|S(A)|\ge(c+\eta)|A|$ for all sufficiently large $|A|$.
\end{corollary}

\begin{proof}
If every matrix is singular, then $c=0$. If the only nonzero matrix
is nonsingular, relabel it $\mathcal L_1$. Coprimality applied with $P=\mathcal L_1^{-1}$
and $Q=I_d$ gives $|\det \mathcal L_1|=1$, and $|S(A)|=|A|$.
In the remaining cases with $c>0$, relabel a nonsingular matrix as
$\mathcal L_1$. At least one other matrix is nonzero. It suffices to
consider $|S(A)|\le(c+1)|A|$. Lemma~\ref{lem:model} with $K=c+1$ gives $A'\subseteq[-R,R]^d\cap\Z^d$ with
$|A'|=|A|$, $|S(A')|=|S(A)|$ and $|A'|\ge\delta R^d$ for some $\delta>0$
depending only on the matrices. As $|A|\to\infty$, we have $R\to\infty$.
The two bounds
now follow from Lemma~\ref{lem:dense} since $R^d\ll |A|$, taking
$0<\eta<\min\{1,c\varepsilon\}$ in the second assertion.
\end{proof}

\begin{lemma}\label{lem:profile}
Let $\mathcal L_1,\ldots,\mathcal L_k$ be a coprime family of
nonsingular matrices with $k\ge2$. Fix $\delta>0$ and suppose that
$R_n\ge1$ and $A_n\subseteq[-R_n,R_n]^d\cap\Z^d$ satisfy $R_n\to\infty$,
$|A_n|\ge\delta R_n^d$, and $|S(A_n)|/|A_n|\to c$.
After passage to a subsequence there is a nonempty compact open set
$C\subseteq G$ such that $S(C)$ is compact and open,
$\nu(S(C))=\nu(C)$, and $A_n\subseteq C$ for all sufficiently large $n$. For each fixed $m$ and every class $B$
modulo $b^m$, we have
\[
 \lim_n \frac{|\{x\in A_n:x\in B\}|}{|A_n|}
       =\frac{\nu(B\cap C)}{\nu(C)},
\]
where $x$ is identified with its image in $G$.
\end{lemma}

\begin{proof}
Write $N_n=|A_n|$ and pass to a subsequence as in the proof of
Lemma~\ref{lem:dense}. Here $F=f$, $h=g/c$ and $\int h\,d\nu=T/c=1$. By
\eqref{eq:residue-product} and \eqref{eq:compact-product},
\[
 \int_{G^k}\prod_i f(x_i)^{1-1/k}\prod_j h(S_jx)^{1/k}\,d\nu^k(x)
 =1=\int_{G^k}\prod_i f(x_i)\,d\nu^k(x).
\]
The first integrand is at least the second almost everywhere by
\eqref{eq:residue-product}. They are therefore equal almost everywhere.
Put $E=\{f>0\}$. On $E^k$ we may cancel the positive factors to obtain
$\prod_j h(S_jx)=\prod_i f(x_i)$ almost everywhere. All the factors in
\eqref{eq:residue-amgm} are positive on $E^k$, so equality holds in each
of the $k$ cyclic inequalities. Since all matrices are nonsingular,
all $k$ weights are positive. Equality in the arithmetic--geometric
mean inequality gives $f(x_1)=\cdots=f(x_k)$ almost everywhere on $E^k$.
If $f$ were not essentially constant on $E$, we could choose $t$ so
that both $\{0<f\le t\}$ and $\{f>t\}$ had positive measure. Taking
$x_1$ in the first set and $x_2$ in the second gives a contradiction
on a subset of $E^k$ of positive measure. Hence $f=M\mathbf1_E$
almost everywhere for some $M>0$. By equality in \eqref{eq:residue-amgm},
$h(S_kx)=M$ for almost every $x\in E^k$.

For each $i$, the image of $f\,d\nu$ under $\mathcal L_i$
has a bounded density $p_i$. Indeed, its class average on $v\in G_m$
is $\sum_{\mathcal L_i u=v}f_m(u)\le d_i\|f\|_\infty$. These
averages are compatible, so the $L^2$ argument at the start of the
section gives $p_i$. Put $r=p_1*\cdots*p_k$. By Fubini's theorem,
for each bounded measurable function $\psi$,
\begin{equation}\label{eq:profile-image}
 \int_G r\psi\,d\nu=\int_{G^k}\psi(S_kx)\prod_i f(x_i)\,d\nu^k(x).
\end{equation}
In particular, $\int r\,d\nu=1$. Taking $\psi=\mathbf1_{\{h\ne M\}}$
and using $h(S_kx)=M$ almost everywhere on $E^k$, we see that $r=0$
almost everywhere on $\{h\ne M\}$.

Let $\psi\ge0$ be bounded. Take $u_i=f$, $v_j=h$ for $j\ne k$
and $v_k=h\psi^k$ in \eqref{eq:compact-product}. The integrand
before inserting $\psi$ equals $\prod_i f(x_i)$ almost everywhere,
so \eqref{eq:profile-image} gives
\[
 \int r\psi\,d\nu\le\left(\int h\psi^k\,d\nu\right)^{1/k}.
\]
Let $B$ be any residue class and take $\psi=1+t\mathbf1_B$,
where $-1<t<1$. Since $\int r\,d\nu=\int h\,d\nu=1$, raising the
preceding inequality to the $k$th power gives
\[
 \left(1+t\int_B r\,d\nu\right)^k
     \le 1+\big((1+t)^k-1\big)\int_B h\,d\nu.
\]
The two sides agree at $t=0$, and the inequality holds for both
signs of $t$. Comparing the coefficients of $t$ gives
$\int_B r\,d\nu=\int_B h\,d\nu$. This holds on every residue
class, so the class averages, and hence their $L^2$ limits, coincide.
Thus $h=r$ almost everywhere. Since $r=0$ almost everywhere on
$\{h\ne M\}$, it follows that $h$ takes only the values $0,M$
almost everywhere.

To see that $r$ is continuous, approximate $p_1,p_2$ in $L^2(\nu)$
by their class averages. The convolutions of the class averages
are locally constant. By $\|u*v\|_\infty\le\|u\|_2\|v\|_2$, they
converge uniformly to $p_1*p_2$. Convolution with the remaining $p_i$
preserves continuity. Since every nonempty open set has positive
measure, $r$ takes only the values $0,M$ everywhere. Its positive
set $D$ is therefore compact and open. Choose
$q=b^m$ so that $D=\pi_m^{-1}(D_q)$ for some $D_q\subseteq G_m$.

Let $C_q=\{u\in G_m:f_m(u)>0\}$ and $C=\pi_m^{-1}(C_q)$. For
$v\in G_m$, take $\psi=\mathbf1_{\pi_m^{-1}(v)}$ in
\eqref{eq:profile-image}. Splitting the integral over $G^k$ into residue
classes gives
\[
 \int_{\pi_m^{-1}(v)}r\,d\nu
 =q^{-dk}\sum_{\substack{u_1,\ldots,u_k\in G_m\\
                    \sum_i\mathcal L_i u_i=v}}\prod_{i=1}^k f_m(u_i).
\]
The left side is positive precisely when $v\in D_q$ and the right side
precisely when $v\in S(C_q)$. Thus $S(C_q)=D_q$. Since
$\int_C f\,d\nu=1$ and $f\le M$, Lemma~\ref{lem:finite-quotients}
gives
\[
 \frac1M\le\nu(C)=\frac{|C_q|}{|G_m|}
      \le\frac{|D_q|}{|G_m|}=\nu(D)=\frac1M .
\]
It follows that $f=M\mathbf1_C$ almost everywhere. Moreover,
\eqref{eq:profile-image} shows that the support of $h\,d\nu$ equals
$S(C)$. Indeed, $S(C)$ is compact, and the preimage of any neighborhood
of a point of $S(C)$ contains a nonempty relatively open subset of
$C^k$, which has positive measure. Thus $S(C)=D$. The asserted limits
for input classes follow from the definition of $f_m$ and $M=1/\nu(C)$.

It remains to show that $A_n\subseteq C$ for all sufficiently large $n$.
Suppose otherwise. Since there are only finitely many classes modulo $q$,
some class $z\notin C_q$ meets $A_n$ for infinitely many $n$.
Restrict to these $n$. Fix $i$ and choose any $u_j\in C_q$ for $j\ne i$.
Write
\[
 v=\mathcal L_i z+\sum_{j\ne i}\mathcal L_j u_j\in G_m .
\]
Each class in $C_q$ contains $(M/q^d+o(1))N_n$ points of $A_n$.
Fix one point of $A_n$ in class $z$. Since $k\ge2$, we can choose
an index $j_0\ne i$ and fix a point of $A_n$ in class $u_j$ for
every $j\ne i,j_0$.
Varying the point in class $u_{j_0}$ gives distinct sums, since
$\mathcal L_{j_0}$ is injective on $\Z^d$. Taking the limit along the
chosen subsequence gives $g_m(v)\ge M>0$. Since $g=cM\mathbf1_D$ almost
everywhere, we have $v\in D_q$. Thus
\[
 \mathcal L_i(C_q\cup\{z\})+\sum_{j\ne i}\mathcal L_j C_q
       =D_q\qquad(1\le i\le k).
\]
Apply \eqref{eq:cyclic-sets} with one input $C_q\cup\{z\}$ and the
other $k-1$ inputs equal to $C_q$. This gives
\[
 (|C_q|+1)|C_q|^{k-1}\le |D_q|^k=|C_q|^k,
\]
which is impossible. This proves the assertion.
\end{proof}

\section{The stabilizer of a finite extremal set}
\label{sec:critical-partition}

\begin{lemma}\label{lem:finite-critical-partition}
Let $D_1,\ldots,D_k:G\to G'$ be homomorphisms of finite abelian
groups, and put $S_D(X)=\sum_i D_iX$ and $W=\sum_iD_i$.
Suppose that $|S_D(U)|\ge |U|$ for every subgroup $U\le G$.
Let $X\subseteq G$ be nonempty, and suppose that $Y=S_D(X)$ has the
same cardinality as $X$. If
\[
 H=\{t\in G:X+t=X\},\qquad K=\{s\in G':Y+s=Y\},
\]
then $S_D(H)=K$ and $|H|=|K|$. Moreover, the map
$x+H\mapsto Wx+K$ gives a bijection between the cosets of $H$ in $X$
and the cosets of $K$ in $Y$.
\end{lemma}

\begin{proof}
If $k=1$, applying the hypothesis to $\ker D_1$ shows that $D_1$
is injective. For $s\in K$ and $y\in Y$, both $y+s$ and $y$ belong
to $D_1G$. Thus $s=D_1t$ for some $t\in G$, and $D_1(X+t)=D_1X$
implies $X+t=X$. This gives $K\subseteq D_1H$. Conversely,
$X+t=X$ implies $Y+D_1t=Y$, so $K=D_1H$. The assertion follows
from the injectivity of $D_1$.

Suppose that $k\ge2$. Put $n=|X|=|Y|$ and let
\[
 a(t)=|X\cap(X+t)|,\qquad b(s)=|Y\cap(Y+s)|.
\]
We first prove that
\begin{equation}\label{eq:critical-overlap}
 a(t)=b(Wt)\qquad(t\in X-X).
\end{equation}
For $u=(u_1,\ldots,u_k)\in G^k$, put $s_j(u)=\sum_iD_i u_{i+j}$,
where the subscripts are read modulo $k$. If every $u_i$ belongs to
$X-X$, the sets $A_i=X\cap(X+u_i)$ are nonempty. Since
$\sum_iD_iA_{i+j}\subseteq Y\cap(Y+s_j(u))$, \eqref{eq:cyclic-sets}
gives
\begin{equation}\label{eq:overlap-product}
 \prod_i a(u_i)\le\prod_j b(s_j(u)).
\end{equation}
This also holds when one of the $a(u_i)$ is zero.

Counting pairs in $X^2$ and $Y^2$ according to their difference gives
$\sum_{t\in G}a(t)=\sum_{s\in G'}b(s)=n^2$. Multiplying the $k$th
root of \eqref{eq:overlap-product} by $\prod_i a(u_i)^{1-1/k}$,
summing over $u$, and applying \eqref{eq:cyclic-functional}, we obtain
\begin{align*}
 n^{2k}
 &=\sum_{u\in G^k}\prod_i a(u_i)\\
 &\le\sum_{u\in G^k}\prod_i a(u_i)^{1-1/k}
                         \prod_j b(s_j(u))^{1/k}\\
 &\le\left(\sum_{t\in G}a(t)\right)^{k-1}
        \sum_{s\in G'}b(s)=n^{2k}.
\end{align*}
Thus the first inequality is an equality for every tuple $u$.
Taking $u_1=\cdots=u_k=t\in X-X$, we get
$a(t)^k=a(t)^{k-1}b(Wt)$. Since $a(t)>0$, this proves
\eqref{eq:critical-overlap}.

For $h\in H$ and every $i$, the equality $X+h=X$ gives $Y+D_ih=Y$.
Thus $S_D(H)\subseteq K$. Since $Wx\in Y$ for every $x\in X$ and
$WH\subseteq K$, the map $x+H\mapsto Wx+K$ is well defined.
If $Wx+K=Wx'+K$ for $x,x'\in X$, then $W(x-x')\in K$ and
\eqref{eq:critical-overlap} gives $a(x-x')=b(W(x-x'))=n$.
Hence $X+(x-x')=X$, so $x+H=x'+H$. By injectivity,
\[
 \frac{|X|}{|H|}\le\frac{|Y|}{|K|}.
\]
Since $|X|=|Y|$, we have $|K|\le |H|\le |S_D(H)|\le |K|$.
It follows that $S_D(H)=K$ and that the map is bijective.
\end{proof}

\section{Proof of Theorem~\ref{thm:main}}\label{sec:local-boundary}

If all the matrices are singular, then $c=0$ and the assertion is
immediate. Deleting zero matrices and relabeling the remaining ones
preserves $S(A)$, $c$, irreducibility and coprimality. If only one matrix
$\mathcal L_1$ remains, it is nonsingular, and coprimality gives
$|\det\mathcal L_1|=1$. In this case $|S(A)|=|A|$. If both a
nonsingular matrix and a nonzero singular matrix occur, then
Corollary~\ref{lem:qualitative} gives $|S(A)|\ge c|A|$ for all
sufficiently large $|A|$. For bounded $|A|$ the assertion follows on
increasing $D$.

We may therefore assume that $k\ge2$ and that all the matrices are
nonsingular. Put
\[
 d_i=|\det\mathcal L_i|,\qquad
 \beta_i=\frac{d_i^{1/d}}{\sum_{l=1}^k d_l^{1/d}},\qquad
 \gamma=1-1/d.
\]
Then $0<\beta_i<1$ for each $i$ and $\sum_i\beta_i=1$.
Suppose that the assertion is false. For each positive integer $h$,
choose a finite nonempty $A\subseteq\Z^d$ of least cardinality such
that, on writing $N=|A|$ and $\Delta=cN-|S(A)|$, we have
$\Delta>hN^\gamma$. Since $hN^\gamma<cN$, we have $N\to\infty$ as
$h\to\infty$. Corollary~\ref{lem:qualitative} then gives
$\Delta=o(N)$. Since $|S(A)|<cN$, Lemma~\ref{lem:model} with
$K=c$ allows us to take
$A\subseteq[-R,R]^d\cap\Z^d$ with $R^d\ll N$ and with the same $N$ and
$|S(A)|$. The minimality of $N$ gives
\begin{equation}\label{eq:smaller-set}
 |S(B)|\ge c|B|-\Delta\qquad(\varnothing\ne B\subseteq A).
\end{equation}
Indeed, when $|B|<N$ the error is at most $h|B|^\gamma<\Delta$, and
when $B=A$ equality holds. If every $d_i=1$, Lemma~\ref{lem:box}
applied to the sets $\mathcal L_iA$ gives
$\Delta\ll R^{d-1}\ll N^\gamma$, a contradiction for large $h$.
Thus $q=\operatorname{lcm}(d_1,\ldots,d_k)>1$.

Since $N\le(2R+1)^d$ and $R^d\ll N$, we have $R\to\infty$ and
$N\ge\delta R^d$ with $\delta>0$ depending only on the matrices.
Also $|S(A)|/N\to c$, so Lemma~\ref{lem:profile} applies with $b=q$.
On the resulting subsequence let $C$ be the compact open set in that lemma. Choose a power $q_0$ of $q$ such
that both $C$ and $S(C)$ are unions of classes modulo $q_0$.
Their images modulo $q_0$ have equal cardinality, and reduction
commutes with each $\mathcal L_i$. Let $\Lambda$ and $\Gamma$ be the
inverse images in $\Z^d$ of the stabilizers of the two images,
respectively. Lemma~\ref{lem:finite-quotients} gives the subgroup
inequality modulo $q_0$, so Lemma~\ref{lem:finite-critical-partition} gives
\[
 [\Z^d:\Lambda]=[\Z^d:\Gamma],\qquad
 \mathcal L_i\Lambda\subseteq\Gamma\quad(1\le i\le k).
\]
Write $z_1+\Lambda,\ldots,z_r+\Lambda$ for the cosets above
$C\bmod q_0$, and put $A_j=A\cap(z_j+\Lambda)$.
The cosets $(\sum_i\mathcal L_i)z_j+\Gamma$ are distinct by the same
lemma. In particular the sets $S(A_j)$ are pairwise disjoint.
For all sufficiently large $h$, the sets $A_j$ partition $A$.
Each of the $r$ cosets comprises the same number of classes modulo
$q_0$, so Lemma~\ref{lem:profile} also gives
$|A_j|=N/r+o(N)$ for every $j$. In what follows $q_0$, the lattices,
and their coset representatives are fixed on this subsequence.

Choose matrices $B_\Lambda,B_\Gamma$ whose columns are bases of $\Lambda,\Gamma$,
respectively. Put $T_i=B_\Gamma^{-1}\mathcal L_i B_\Lambda$ and $S_T(E)=\sum_i T_iE$.
The inclusions $\mathcal L_i\Lambda\subseteq\Gamma$ show that the
$T_i$ are integral, and $|\det B_\Lambda|=|\det B_\Gamma|$ gives $|\det T_i|=d_i$.
They are also coprime as a family. Indeed, if $U,V$ are
invertible rational matrices and every $UT_iV$ is integral, then the
matrices $(UB_\Gamma^{-1})\mathcal L_i(B_\Lambda V)$ are integral. Coprimality of the
original family gives $|\det U\det V|\ge1$.

Fix $j$, and write $P=B_\Lambda^{-1}(A_j-z_j)$ and $n=|P|$. For any
nonempty $E\subseteq P$,
\[
 S(z_j+B_\Lambda E)=\Big(\sum_i\mathcal L_i\Big)z_j+B_\Gamma S_T(E).
\]
It follows from \eqref{eq:smaller-set} that
$|S_T(E)|\ge c|E|-\Delta$. The sets $P$ and $T_iP$ lie in boxes
of side $O(R)$. The constants below may depend on the matrices and the
lattice data fixed on this subsequence. They are independent of $h$
and uniform over $1\le j\le r$.

Since $b=q$, the first finite quotient is $G_1=(\Z/q\Z)^d$.
For $u\in G_1$, write $u+q\Z^d$ for the corresponding class in $\Z^d$.
Put $I_i=T_iG_1$ and $v=n/|G_1|$.
By coprimality and Lemma~\ref{lem:finite-quotients},
$\sum_i I_i=G_1$. Since $q q_0\Z^d\subseteq q\Lambda$, the cosets
of $q\Lambda$ in $z_j+\Lambda$ comprise equal numbers of classes
modulo $q q_0$. By Lemma~\ref{lem:profile} these cosets each contain
$n/|G_1|+o(N)$ points of $A_j$. In the coordinates of $P$ this gives
\begin{equation}\label{eq:local-residue-uniformity}
 |P\cap(u+q\Z^d)|=v+o(N)\qquad(u\in G_1).
\end{equation}
For $y\in I_i$, define $g_i(y)$ by
\[
 |T_iP\cap(y+q\Z^d)|=d_i(v+g_i(y)).
\]
By Smith normal form and $d_i\mid q$, every $y\in I_i$ has $d_i$
preimages in $G_1$. Since $T_i$ is injective on $\Z^d$,
\eqref{eq:local-residue-uniformity} gives $g_i(y)=o(N)$.
Also $|I_i|=|G_1|/d_i$ and $|T_iP|=n$, whence
\[
 \sum_{y\in I_i}g_i(y)=0,\qquad M:=\max_{\substack{1\le i\le k\\ y\in I_i}}|g_i(y)|=o(N).
\]

For $s\in G_1$, put $B_s=|S_T(P)\cap(s+q\Z^d)|$. Fix $y_i\in I_i$
for each $i$ and write $u_i=v+g_i(y_i)$. Since
$v=N/(r q^d)+o(N)$ and $M=o(N)$, all $u_i\asymp N$.
In $T_iP\cap(y_i+q\Z^d)$ subtract the representative of $y_i$ in
$\{0,\ldots,q-1\}^d$ and divide by $q$. The resulting sets are contained in a box of radius $O(R)$, so
Lemma~\ref{lem:box} gives
\[
 B_{\sum_i y_i}
 \ge \left(\sum_i(d_i u_i)^{1/d}\right)^d-O(N^\gamma)
 =c\left(\sum_i\beta_i u_i^{1/d}\right)^d-O(N^\gamma).
\]
For $|t|\le1/2$, Taylor's formula gives
$(1+t)^{1/d}=1+t/d+O_d(t^2)$. Since $|g_i(y_i)|\le M=o(v)$
and $\sum_i\beta_i=1$, it follows that
\[
 \sum_i\beta_i(u_i/v)^{1/d}
 =1+\frac{1}{dv}\sum_i\beta_i g_i(y_i)+O_d(M^2/v^2).
\]
The sum in the linear term has absolute value at most $M$. Raising
both sides to the $d$th power and multiplying by $v$ therefore gives
\[
 \left(\sum_i\beta_i u_i^{1/d}\right)^d
 =v+\sum_i\beta_i g_i(y_i)+O_d(M^2/v).
\]
As $v\asymp N$, the preceding lower bound for $B_{\sum_i y_i}$ becomes
\begin{equation}\label{eq:local-slice}
 B_{\sum_i y_i}\ge cv+c\sum_i\beta_i g_i(y_i)-O(N^\gamma+M^2/N).
\end{equation}

Fix $i$ and put $J_i=\sum_{l\ne i}I_l$. For each $t\in G_1/J_i$, let
\[
 P_t=\{u\in P:T_i u\bmod q\in t\},\qquad
 \bar g_i(t)=\frac{1}{|I_i\cap t|}\sum_{y\in I_i\cap t}g_i(y).
\]
Since $I_i+J_i=G_1$, every intersection $I_i\cap t$ has cardinality
$|I_i||J_i|/|G_1|=|J_i|/d_i$. Consequently,
\[
 |P_t|=\sum_{y\in I_i\cap t}d_i(v+g_i(y))
      =|J_i|(v+\bar g_i(t)).
\]
In particular, all $P_t$ are nonempty for large $h$.
Every element of $S_T(P_t)$ has residue in $t$, since each summand
with index $l\ne i$ has residue in $J_i$. Hence the sets
$S_T(P_{t'})$ for $t'\ne t$ lie in distinct cosets of $J_i$ modulo
$q$ and are disjoint from the part of $S_T(P)$ counted by
$\sum_{s\in t} B_s$. Using the change of coordinates from $P$ to
$A_j$ and the disjointness of the $S(A_\ell)$, we obtain
\[
 |S(A)|\ge \sum_{\ell\ne j}|S(A_\ell)|
              +\sum_{t'\ne t}|S_T(P_{t'})|+\sum_{s\in t}B_s .
\]
The sets $A_\ell$ with $\ell\ne j$ and $z_j+B_\Lambda P_{t'}$ with $t'\ne t$
have total cardinality $N-|P_t|$. Applying \eqref{eq:smaller-set}
to these sets, and using that their number is at most $r+[G_1:J_i]$,
gives
\[
 \sum_{s\in t}B_s
 \le |S(A)|-c(N-|P_t|)+O(\Delta)=c|P_t|+O(\Delta).
\]
Thus $|J_i|^{-1}\sum_{s\in t}B_s\le c(v+\bar g_i(t))+O(\Delta)$.

Now fix $y_i=y\in I_i\cap t$ in \eqref{eq:local-slice} and average
over the remaining $y_l\in I_l$. Their sum takes each value in $J_i$
equally often, and $\sum_{y_l\in I_l}g_l(y_l)=0$ for every $l\ne i$.
Comparing with the upper bound just proved, we obtain
\[
 \beta_i g_i(y)\le \bar g_i(t)+E,\qquad
 E=C_1(\Delta+N^\gamma+M^2/N),
\]
where $C_1$ is independent of $i,j,t$ and $h$.
Averaging over $y\in I_i\cap t$ gives
$\bar g_i(t)\ge -E/(1-\beta_i)$, since $k\ge2$ and $\beta_i<1$.
The intersections $I_i\cap t$ have equal sizes, so
$\sum_{t\in G_1/J_i}\bar g_i(t)=0$. Summing the lower bound over
the other cosets gives
\[
 \bar g_i(t)\le \frac{[G_1:J_i]-1}{1-\beta_i}E .
\]
It follows that $g_i(y)\le C_2E$ for every $y\in I_i$, with $C_2$
independent of $i,j$ and $h$. Since $\sum_{z\in I_i}g_i(z)=0$, we have
\[
 g_i(y)=-\sum_{\substack{z\in I_i\\z\ne y}}g_i(z)
       \ge-(|I_i|-1)C_2E.
\]
Hence, for some fixed $C_0$,
\[
 M\le C_0(\Delta+N^\gamma)+C_0 M^2/N .
\]
For all sufficiently large $h$, we have $C_0 M/N\le1/2$ since
$M=o(N)$. As $N^\gamma<\Delta/h$, it follows that $M\ll\Delta$.

Finally, average \eqref{eq:local-slice} over all $(y_1,\ldots,y_k)$
with $y_i\in I_i$. Since $\sum_i I_i=G_1$, each residue occurs equally
often as their sum. The functions $g_i$ have mean zero, so
\[
 |S(A_j)|=\sum_{s\in G_1}B_s\ge cn-O(N^\gamma+\Delta^2/N).
\]
Summing over the $r$ disjoint sets $S(A_j)$ and using
$\sum_j |A_j|=N$, we obtain
\begin{equation}\label{eq:final-deficit}
 \Delta\ll N^\gamma+\Delta^2/N.
\end{equation}
Dividing by $\Delta>0$ gives
$1\ll N^\gamma/\Delta+\Delta/N$. The first term is less than $1/h$,
and the second tends to zero by Corollary~\ref{lem:qualitative}.
This contradiction proves Theorem~\ref{thm:main}.\qed

\end{document}